\documentclass[12pt]{article}

\usepackage{amssymb}
\usepackage{amsthm}
\usepackage{amsfonts}
\usepackage[T1]{fontenc}
\usepackage{epsfig}
\usepackage[lflt]{floatflt}
\usepackage{epsfig}
\usepackage{graphicx}
\usepackage{amsmath}
\usepackage{amssymb}
\usepackage{ulem}
\usepackage{color}
\usepackage{subfigure}

\usepackage[utf8]{inputenc}
\usepackage{amsthm}
\usepackage{amsfonts}
\usepackage[T1]{fontenc}
\usepackage{epsfig}
\usepackage[utf8]{inputenc}
\usepackage{hyperref}
\usepackage{wrapfig} 
\usepackage{soul}
\usepackage[lflt]{floatflt}
\usepackage{epsfig}
\usepackage{graphicx}
\usepackage{amsmath}
\usepackage{amssymb}
\usepackage{color}
\usepackage{subfigure}
\usepackage[english]{babel}
\usepackage{empheq}
\usepackage{caption}
\usepackage{stmaryrd}
\usepackage{comment}

\usepackage{makeidx}
\usepackage{latexsym}
\usepackage{enumerate}
\usepackage{anysize}
\marginsize{2cm}{2cm}{2.5cm}{2.5cm}

\usepackage{mathrsfs}

\numberwithin{equation}{section}
\newtheorem{theo}{Theorem}[section]
\newtheorem{defi}[theo]{Definition}
\newtheorem{prop}[theo]{Proposition}

\newtheorem{coro}[theo]{Corollary}
\newtheorem{remark}[theo]{Remark}

\newcommand{\dd}{{\rm d}}

\newcommand{\eps}{\varepsilon}
\newcommand{\al}{\alpha}
\newcommand{\la}{\lambda}
\newcommand{\p}{\partial}
\newcommand{\be}{\beta}
\newcommand{\G}{\Gamma}

\newcommand{\rmd}{{\rm d}}

\newcommand*{\uz}{u_{0}}

\newcommand*{\ve}{\varepsilon}

\newcommand{\bR}{\mathbb{R}}

\newcommand{\sE}{\mathscr{E}}
\newcommand{\sG}{\mathscr{G}}

\definecolor{wineRed}{rgb}{0.7,0,0.3}

\newcommand{\vfi}{\varphi}
\newcommand{\cC}{ {\cal C}}

\usepackage[pagewise]{lineno}

\title{
On problems governed by the one-dimensional space fractional diffusion equation with Caputo flux}
\author{ Sabrina  Roscani$^{1,2}$, Piotr Rybka$^3$ and Lucas Venturato $^{1,2}$ 
}
\date{}

\begin{document}

\maketitle

\begingroup
\renewcommand{\thefootnote}{}
\footnotetext{

\noindent $^{1}$ Consejo Nacional de Investigaciones Científicas y Técnicas (CONICET), Buenos Aires C1425FQB, Argentina \\ 
$^2$ Departamento de Matemática, Facultad de Ciencias Empresariales, Universidad Austral, Paraguay 1978,
Rosario S2000FZF, Argentina\\
$^3$ Faculty of Mathematics, Informatics and Mechanics, University of Warsaw, ul. Banacha 2 02-097 Warszawa, Poland\\
\noindent Email: \color{blue}{sroscani@austral.edu.ar, rybka@mimuw.edu.pl, lventurato@austral.edu.ar}}
\endgroup

\begin{abstract}
We give an overview of the space-fractional diffusion equation with Caputo flux in the one-dimensional space and review the state of the art. We discuss suitable boundary conditions, showing that high 
regularity at the left endpoint forces the fractional flux to vanish there. We discuss the scope and limitations of three approaches to existence and uniqueness: integral representation formulas, viscosity solutions, and dissipative operator theory. We consider  the associated fractional Stefan problem, reviewing existence and uniqueness results and describing explicit self-similar solutions whose free boundaries are proportional to $t^{1/(1+\alpha)}$. Finally, we discover when self-similar solutions to the Dirichlet and fixed flux/fractional Neumann problems coincide.

\end{abstract}



\section{Introduction}\label{intro}
Our aim is to give a broad picture of the space-fractional diffusion equation 
\begin{equation}\label{FDE}
u_t = \frac\partial{\partial x} D_x^\al u, \qquad (x,t) \in (0,b)\times (0,\infty)
\end{equation}
and to review the current state of the art.

We stress that the origin of this problem lies in modeling. Probably, the best known application of \eqref{FDE} is the model of a fluid flow through a heterogeneous porous material, as an example serves the Green--Ampt infiltration model, see \cite{Vo2011}. More examples are provided in a review paper \cite[Section 3]{suzuki} which also discusses the modeling of turbulence by means of the Caputo derivative, see \cite[Section 4]{suzuki} or \cite{leoni}. In \cite{Drapaca} we can find information about models of visco-elasto-plasticity using the  Caputo space derivative. Other modeling applications of this operator are listed in \cite{zindales}.

The starting point of these models is the law of conservation of mass, see e.g. \cite{gurtin},
\begin{equation*}
 \rho c\,\frac{\partial u}{\partial t} + \frac{\partial q}{\partial x} =0.
\end{equation*}
Here, $\rho>0$ is the density and $c>0$ is the specific 
material capacity, both assumed constant.
In the classical case of Fourier's law, where $u$ is the temperature, the heat flux is $q = - k\,\frac{\partial u}{\partial x}$, where $k>0$ is the thermal conductivity. In the Green--Ampt model, however, the situation is different: the flux must account for the inhomogeneity of the porous medium, and it takes the form
\begin{equation}\label{q-elegido}
 q_{\alpha}(x,t)=-  k_\al\,D_x^{\al} u(x,t),
\end{equation}
where $D_x^{\al}$ denotes the Caputo derivative of order $\al\in (0,1)$ and $k_\al=k\cdot\nu_\al$, with $\nu_\al$ a constant chosen to preserve dimensional consistency. More precisely,
\begin{equation}\label{q-elegido-0}
 q_{\al}(x,t)=-\frac{k_\al}{\G(1-\al)} \int_0^x \,u_x(p,t)(x-p)^{-\al}\, \mathrm{d}p.
\end{equation}
This means that the flux at time $t$ and position $x$ is a weighted sum of all local fluxes at positions between the left endpoint of the slab ($x=0$) and the current position $x$, in which the nearest local fluxes carry more weight than the farthest ones. We see that the Caputo derivative is intrinsically one-dimensional and does not extend easily to higher dimensions, which is why we restrict ourselves to $d=1$. In Subsection \ref{FDDefs} we present a crash course on the fractional calculus and we will explain the structure of the right-hand-side of \eqref{q-elegido-0}.

Once we adopt \eqref{q-elegido} and follow the convention that all the constant in this equation are one,  
then the balance equation  becomes the fractional diffusion equation \eqref{FDE}.
Of course, this eq. 
must be supplemented with an initial condition $u_0$. 
The Caputo derivative will be applied here only to the spatial variable, hence we will drop  the subscript $x$ and we will write $D^\al.$

In fact,  equation \eqref{FDE}  represents a family of problems indexed by a parameter $\al\in(0,1)$. Formally, the endpoint $\al=0$ corresponds to the transport equation, while for $\al=1$ we face the classical heat conduction problem. This suggests that methods suitable for the extremal cases of $\al$ could be useful, but their supply is limited. One of them is the comparison principle, see   Subsections \ref{extremos} and \ref{viscosity}.

Another general method is to try to find special solution by reducing the number of variables in \eqref{q-elegido}. One of the approaches in this direction is to exploit the similarity variables, see Subsection \ref{SubsectSimilar}. We expect that we could find in this the fundamental solution and a representation formula, see Subsection \ref{fundSol}. 

The first instance in which we see that \eqref{FDE} differs from the heat equation is the question of the boundary conditions. Let us first assume that a fixed monitoring device is placed at $x=0$. Since the flux is no longer equal to $-ku_x$ we face three options:
\begin{itemize}
\item[(a)] fix the temperature, i.e.\ $u(0,t) = g(t)$;
\item[(b)] fix the flux, i.e.\ $D^\al u (0^+,t)= -h(t)$;
\item[(c)] fix the slope, i.e.\ $u_x(0,t) =\sigma(t)$.
\end{itemize}
We will see in  Proposition \ref{propo frac}  that option (c) is the least suitable, because it forces a degree of regularity on the solutions that implies $D^\al u(0,t) =0$.

At the right endpoint there are more possibilities, for the notation clarity we will denote a fixed endpoint by $b$ and a moving one by $s(t)$. If we consider a fixed bounded  region, then 
boundary conditions analogous to (a)--(c) can be imposed. We may also consider \eqref{FDE} on $(0,\infty)$, which raises the question of the boundary condition at infinity. Finally, if the right endpoint depends on time, i.e.  $x=s(t)$, we obtain a moving boundary problem. 

Section \ref{SectionExist} addresses available existence and uniqueness results for these problems from different point of views. We present three types of result. We first deal in Subsection \ref{fundSol} with the integral representation formulas derived in \cite{NaRySa2022} with the help of the fundamental solution $\sE$. Since they are explicit they seem easy, however, the properties of $\sE$ are not obvious, e.g. positivity. A limitation of the representation formulas is that they apply only to the half-line domain. 

In Subsection \ref{viscosity} we recall  the viscosity solutions, which take advantage of the comparison principle. This approach was developed in \cite{NaRy}. We not only show existence and uniqueness but also continuity of solutions. However, great potential does not seem fully developed in the sense of the lack of treatment of the free boundary problems.  

The last part of Section \ref{SectionExist} is devoted to the most fruitful approach based on sectorial 
operators and the theory of evolution processes, which permitted not only treating of \eqref{FDE} in the fixed domain for various boundary conditions but also to deal with the Stefan problem associated with \eqref{FDE}. The basic observation underlying this development is the observation that $-\frac\partial{\partial x} D^\al$ is an dissipative operator, see \cite{Ry1-2020}, hence making the general theory applicable. This observation was further used to study the Stefan problem, see next Section.

We discuss the  limitations  and shortcomings of these methods, e.g. regarding the regularity. At the same time we show that eq. \eqref{FDE} admits a family of self-similar solutions capable of describing superdiffusive behavior in terms of the fractional order parameter $\alpha$. 

Section \ref{SectionSte} is completely devoted to the Stefan problem, which has been studied in \cite{RoRyVe2022,RoRyVe2026,Rys2020}. Recall that a Stefan problem is a free boundary problem for a (typically parabolic) PDE that models phase change processes such as melting or solidification, in which the position of the moving interface separating the phases is unknown and is governed by an energy balance condition, the so-called Stefan condition, which relates the interface velocity to the jump of the heat flux across it. 
More precisely, 
the motion of the free boundary $x=s(t)$, here $s(0)=s_0$ is given, is determined by the Rankine--Hugoniot condition $\llbracket q \rrbracket_l^s=-\rho\ell\dot{s}(t)$, $\ell$ the latent heat of fusion per unit mass, and $\llbracket q \rrbracket_l^s=q(s(t)^+,t)-q(s(t)^-,t)$ is the jump of the heat flux. If the temperature in the solid phase is constant (one-phase problem), then the  heat flux vanishes there, and we obtain the fractional Stefan condition
\begin{equation}\label{Fr-St-Cond}
    \rho \ell \dot{s}(t)=- k_\al\,(D_x^\alpha u)(s(t),t), \qquad t\in(0,T),
\end{equation}
understood as the limit $x\to s(t)^-$. This condition is coupled with  equation \eqref{FDE} in the moving domain
\begin{equation}\label{Q-s-T} 
Q_{s,T}=\{(x,t):0<x<s(t),0<t<T\},\end{equation}
and the conditions $u(s(t),t)=U_m$ and $u(x,0)=u_0(x)$, where $U_m$ is the melting temperature.

Among the early contributions to this subject, Voller \cite{Vo2014} studied a limiting Stefan problem involving fractional derivatives in both time and space. The same author also investigated fractional Stefan problems within both sharp-interface and diffuse-interface frameworks. More recently, selfsimilar solutions to  space-fractional Stefan problems with Caputo spatial derivatives have been studied in \cite{CaRoVeVo2025,GueRoTaVe2025,RoTaVe2022}. Particular attention is devoted to the characterization of the free boundary, which is described by a function of the form $$s(t)=\eta_\al t^{1/(1+\al)}.$$

Since the free boundary grows with an exponent greater than $\frac12$, the model exhibits behavior which we call superdiffusive, despite the order of the spatial fractional derivative being less than two.

\section{Preliminaries on fractional calculus and fractional diffusion equations}\label{SectionPre}
\subsection{Basic definitions and relevant properties}\label{FDDefs}
For a comprehensive introduction to fractional calculus, including the main definitions, properties, and analytical techniques, we refer the reader to the books by Kilbas et al. \cite{SaKiMa1993} and Jin \cite{Ji2021}, the latter providing a particularly useful introduction to fractional diffusion equations and their mathematical analysis.
Now, we present  the basic definitions and properties, starting from the Riemann-Liouville  fractional integral of order $\alpha>0$. It is defined for $u \in L^1(0,b)$ by
$$
I^\alpha u (x) =\frac{1}{\Gamma(\alpha)}\int_0^x{\frac{u(z)dz}{(x-z)^{1-\al}}},\quad \text{for a.e. } x\in (0,b).
$$

For $0<\alpha<1$ and an absolutely continuous functions $u$ (this function space is denoted by $AC[0,b]$), the Riemann-Liouville derivative is defined by
\begin{equation*}\partial^\al u (x) = \frac d{dx}[ \,I^{1-\al} u](x) 
\end{equation*}
and the Caputo derivative as
$$
D^\al u(x)=\partial^\al[u-u(0)](x).$$

In particular, for every $\be>-1$

\begin{equation}\label{Ial-t-be} I^{\al}(x^\be)=\frac{\G(\be+1)}{\G(\be+\al+1)}x^{\be+\al} 
\text{ and }\quad  
\partial^{\al}(x^{\be})= \begin{cases}
\frac{\G(\be+1)}{\G(\be-\al+1)}x^{\be-\al} & \text{ if } \be\neq \al-1,  \\
0 & \text{ if } \be= \al-1, 
\end{cases}
\end{equation}
from where it  immediately follows that 
\begin{equation}\label{DRL-L}
\partial^{\al}(C)=\frac{C}{\G(1-\al)x^\al}.
\end{equation}

If we treat the Riemann-Liouville integral and derivative from the point of view of the functional analysis, then we ask about the domain of $\partial^\al$ or the range of $I^\al$. In order to describe them we need the fractional Sobolev space ${}_{0}H^{\al}$, characterized by
\begin{equation}\label{SobolevSpaces}
{}_0H^\al(0,b)=
\begin{cases}
H^\al(0,b),
&0<\al<\frac12,\\[1mm]
\displaystyle
\left\{v\in H^{1/2}(0,b):
\int_0^b\frac{|v(x)|^2}{x}\,\mathrm dx<\infty\right\},
&\al=\frac12,\\[3mm]
\left\{v\in H^\al(0,b):v(0)=0\right\},
&\frac12<\al\leq1
\end{cases}
\end{equation}
The answer to the question stated above is 

 the following proposition.

\begin{prop}\label{isom}\cite[Theorem 2.1]{GoLuYa2015}
For $\al\in (0,1]$ the operators
$I^\al: L^{2}(0,b)\longrightarrow {}_{0}H^{\al}(0,b)$ and $\partial^{\al}:{}_{0}H^{\al}(0,b)\longrightarrow L^{2}(0,b)$ are isomorphism.
\end{prop}

It is interesting to know what is the result of composing different kind of derivatives. We give a partial answer below.

\begin{prop}\cite[Proposition 2.7]{RoRyVe2022}\label{propo frac} Let us suppose that
 
$\al \in (0,1)$. 
\begin{enumerate}
\item For every  $u \in AC[0,b]$ we have 
\begin{equation*}
    \partial^{1-\alpha}D^{\al} u=u', \qquad a.e. \text{ in } (0,b).
\end{equation*}
If, in addition, $I^{1-\al}u' \in AC[0,b]$, then
\begin{equation}\label{ppal-rel-1}
\frac{d}{d x}D^\alpha u=\partial^\alpha u', \qquad a.e. \text{ in } (0,b).
\end{equation}

\item 
If $u\in H^{1+\al}(0,b)$ and $\al \in (0,1)$, then $D^\al u(0^+) = 0$. 
\end{enumerate}
\end{prop}
The last part says that if $u$ is smooth up to the boundary of its domain of definition, then the fractional flux must vanish there.

The following observation shows that the Riemann-Liouville derivative is a positive operator acting on $L^2(0,b).$ This will help establishing that operator $-\frac \partial{\partial x}D^\al$ is dissipative.
\begin{prop}\cite[Proposition 6.10]{KuYa2018}\label{p-pos}
If $w \in AC[0, L]$, then for any $\al \in (0,1)$ the following equality holds
\[
\int_{0}^{L} \partial^{\al}w(x) \cdot w(x)dx = \frac{\alpha}{4} \int_{0}^{L} \int_{0}^{L} \frac{|{w(x)-w(p)}|^{2}}{|{x-p}|^{1+\alpha}}\rmd p \rmd x
\]
\[
+\frac{1}{2\Gamma(1-\al)}\int_{0}^{L} [(L-x)^{-\al} + x^{-\al}]|{w(x)}|^{2} \rmd x.
\]
Hence, there exists a positive constant $c(\al)$ which depends only on $\al$, such that
\begin{equation}\label{esti-1}
\int_{0}^{L} \partial^{\al}w(x) \cdot w(x)\rmd x  \geq c(\al)[1+L^{-\al}] \|{w}\|_{H^{\frac{\al}{2}}(0,L)}^{2}.
\end{equation}
\end{prop}

\subsection{The 
maximum principle}\label{extremos}
The classical maximum principle relies on the fact that the second derivative of a smooth function is nonpositive at an interior maximum point $\hat{x}$. A fractional analogue of this observation appears in slightly different forms in \cite{Ry1-2020} and \cite{NaRy}. We recall the version stated in \cite{RoRyVe2022}.
\begin{prop}\cite[Proposition 2.10]{RoRyVe2022}\label{nonpositivity}
Let $\al \in (0,1)$ and $u\in AC[0,b]$ 
be such that there exists $\beta > \frac{1}{2}$ with the property that $u' \in H^{\al+\beta}(\ve,b)$ for every $\ve > 0$. Then $\frac{d}{dx} D^\al u$  is continuous on $(0,b]$ and
if $u$ attains its local maximum (respectively, minimum) at $\hat{x}\in (0,b)$ which is a global maximum, (respectively, minimum), on $[0,\hat{x}]$, then  $(\frac{d}{dx} D^{\al} u)(\hat{x})~\leq~0$ (respectively, $(\frac{d}{dx} D^{\al} u)(\hat{x})~\geq~0$). Furthermore, if $u$ is not constant on $[0,\hat{x}]$, then $(\frac{d}{dx} D^{\al} u)(\hat{x})~<~0$, (respectively, $(\frac{d}{dx} D^{\al} u)(\hat{x})~>~0$).

\end{prop}

Taking this into account we will note the maximum principle for the diffusion operator acting on a non-cylindrical  domain 

$Q_{s,T}$ defined in \eqref{Q-s-T}. We recall that its parabolic boundary is
\[
\partial_P Q_{s,T}
=
([0,s_0]\times\{0\})
\cup(\{0\}\times[0,T])
\cup\{(s(t),t):0\leq t\leq T\}.
\]
We restrict our attention to the case when the sections $Q_{s,T} \cap \{ t= \tau\}$ expand as $\tau$ increases, but not too fast,  i.e. there is such  $M>0$ that
\begin{equation}\label{zals}
s\in C^{0,1}([0,T]),\qquad
0\leq\dot{s}(t)\leq M
\quad\text{for a.e. }t\in(0,T), \quad\text{ and }\dot s(0)>0, \ s(0)=s_0\geq0.
\end{equation}

\begin{theo}\label{weakPrinc}{(Weak Maximum Principle). \cite[Theorem 2.15]{RoRyVe2022}} Let $s$ satisfy \eqref{zals}, $f\in C(\overline{Q}_{s,T})$

and let $u$ be a solution  to the  equation
$$ {u}_t-\frac{\p}{\p x} D^{\al} u=f\quad \text{in }\, Q_{s,T} $$
such that  $u\in C(\overline{Q_{s,T}})$, $ u_t$ and $ \frac{\partial}{\partial x} \, D^{\al}u\in C(Q_{s,T})$,  $u(\cdot,t)\in AC[0,s(t)]$ for all $t\in (0,t)$. We also assume 
that  
there is 
$\beta > \frac{1}{2}$  such that for every  $t\in (0,T)$  and every $ 0<\ve<\omega < s(t)$,  $u_{x}(\cdot,t) \in H^{\al+\beta}(\ve,\omega)$.

Then $u$ attains its maximum (resp. minimum) on $\p_P Q_{s,T}$ if $f\leq 0$, (resp.  
if $f\geq 0$).\end{theo}

Finally, we take into account the boundary conditions which $u$ satisfies. This leads us to 
the comparison principle which is a direct application of Theorem \ref{weakPrinc} and the proof for the fractional flux boundary conditions is given in \cite[Proposition 2.16]{RoRyVe2022}.
\begin{prop}\label{comparacion}
Let us assume that  $s$  and $u$ satisfy the assumptions of the previous theorem. If in addition $f\ge 0$ 
and
\begin{equation*}
\begin{array}{cll}
(i) & {v}_t(x,t)-\frac{\p}{\p x} D^{\al} v(x,t)\geq0, & 0<x<s(t), 0<t<T,\\
(iii) & v(s(t),t)\geq 0, & 0<t<T,\\
(iv) & v(x,0)\geq 0, & 0<x<s(0)=s_0,\\
\end{array}
\end{equation*}
with 
$(ii)$ $ v(0,t)\geq 0 $ in $(0,T) $ or
$(ii')  \, D^{\al} v(0,t)=-h(t)\leq 0$ in $(0,T)$. 
Then, $v(x,t)\geq 0 \text{ on } Q_{s.T}.$
\end{prop}

\subsection{The self-similar variable and the Kilbas-Saigo Mittag-Leffler function}\label{SubsectSimilar}

The scaling of the diffusion equation follows from the
homogeneity of its spatial operator. For $\lambda>0$, let
$f_\lambda(x)=f(\lambda x)$. Whenever the following expressions are
well defined, a change of variables gives, see \cite[Corollary 1]{NaRySa2022},
\[
D^\alpha f_\lambda(x)=\lambda^\alpha(D^\alpha f)(\lambda x),
\qquad
\frac{d}{dx}D^\alpha f_\lambda(x)
=\lambda^{1+\alpha} \frac d{dy}
D^\alpha_y f 
(\lambda x).
\]
Consequently, if $u$ is a solution to the fractional diffusion
equation \eqref{FDE} in $\bR_+^2$, then
\[
u_\lambda(x,t)=u(\lambda x,\lambda^{1+\alpha}t)
\]
solves the same equation  in $\bR_+^2$. 

If we take $\lambda = t^{-\frac1{1+\al}}$, then we see that $u_\lambda$ depends only on 

\begin{equation}\label{sim-var}
z:=\frac{x}{t^{\frac{1}{1+\alpha}}}
\end{equation}
investigated in \cite{NaRySa2022,RoTaVe2022}.

We first seek solutions of \eqref{FDE} of the form $u(x,t)=w(z)$.
Substituting this expression into \eqref{FDE}, we find that the profile \(w\) satisfies
\begin{equation}\label{FODE}
\frac{z}{1+\alpha}w'(z)+\frac{d}{dz}D^\alpha w(z)=0.
\end{equation}
Introducing the notation \(\theta=w'\) and using \eqref{ppal-rel-1}, the latter equation can be rewritten as
\begin{equation}\label{FODE-RTV}
\frac{z}{1+\alpha}\theta(z)+\partial^\alpha\theta(z)=0.
\end{equation}

A different self-similar representation is obtained when we look for a candidate for a fundamental solution which incorporates an additional time-dependent scaling factor corresponding to the demand of the mass conservation. Thus, following 
\cite{NaRySa2022}, we consider solutions of the form
\[
u(x,t):=t^{-\frac{1}{1+\alpha}}\phi(z).
\]
In this case, the corresponding profile \(\phi\) satisfies
\begin{equation}\label{FODE-Piotr-derivative}
\frac{d}{dz}\left(\frac{z}{1+\alpha}\phi(z)+D^\alpha \phi(z)\right)=0.
\end{equation}
Consequently, since we are interested in smooth solutions we arrive at 
\begin{equation}\label{FODE-Piotr}
\frac{z}{1+\alpha}\phi(z)+D^\alpha \phi(z)=0.
\end{equation}

The two reductions \eqref{FODE-RTV} and \eqref{FODE-Piotr} will be the starting point for the construction of explicit self-similar solutions. Their analysis is closely related to a particular family of special functions, namely, the three-parameter Mittag-Leffler functions introduced by Kilbas and Saigo. For \(\alpha>0\), \(m>0\), and a parameter \(l\) satisfying
\[
\alpha(jm+l)\neq -1,-2,-3,\ldots,
\qquad j=0,1,2,\ldots,
\]
the three-parameter Mittag-Leffler function \(E_{\alpha,m,l}\) is defined by the power series
\begin{equation}\label{ML-3param}
E_{\alpha,m,l}(z)=\sum_{n=0}^\infty c_n z^n,
\end{equation}
where \(c_0=1\) and, for \(n=1,2,3,\ldots\),
\[
c_n=\prod_{j=0}^{n-1}
\frac{\Gamma(\alpha(jm+l)+1)}
{\Gamma(\alpha(jm+l+1)+1)}.
\]

This family includes several classical special functions as particular cases. Indeed, we have \(E_{1,1,0}(z)=e^z\), while setting \(m=1\) and \(l=0\) recovers the classical one-parameter Mittag-Leffler function,
$E_{\alpha,1,0}(z)=E_\alpha(z).$

In order to obtain explicit solutions to \eqref{FODE-RTV} and \eqref{FODE-Piotr}, we  recall a fractional differentiation formula for the three-parameter Mittag-Leffler function. The following result is a direct consequence of a suitable choice of parameters in the more general theorem established in \cite[Theorem 4]{KiSa1996}. We state it here, 
because of its relevance to the subsequent analysis.

\begin{theo}\label{MLintder}
For every \(\alpha\in(0,1)\) and \(x>0\), the following identities hold:
\begin{equation}\label{ODE-P}
\partial^\alpha\left[
E_{\alpha,1+1/\alpha,1/\alpha}
\left(-\frac{x^{\alpha+1}}{1+\alpha}\right)
\right]
=
\frac{1}{\Gamma(1-\alpha)}x^{-\alpha}
-\frac{x}{1+\alpha}
E_{\alpha,1+1/\alpha,1/\alpha}
\left(-\frac{x^{\alpha+1}}{1+\alpha}\right),
\end{equation}
and
\begin{equation}\label{ODE-S}
\partial^\alpha\left[
x^{\alpha-1}
E_{\alpha,1+1/\alpha,1}
\left(-\frac{x^{\alpha+1}}{1+\alpha}\right)
\right]
=
-\frac{x^\alpha}{1+\alpha}
E_{\alpha,1+1/\alpha,1}
\left(-\frac{x^{\alpha+1}}{1+\alpha}\right).
\end{equation}
\end{theo}

A direct application of \eqref{ODE-S} gives that the function
\begin{equation}\label{sigma}
\sigma_\alpha(w):=
w^{\alpha-1}
E_{\alpha,1+1/\alpha,1}
\left(-\frac{w^{1+\alpha}}{1+\alpha}\right).
\end{equation}
is a solution to \eqref{FODE-RTV}.  Therefore, integrating this profile yields a family of self-similar solutions to the original equation \eqref{FDE} given by 

\begin{equation}\label{solu}
u(x,t)=A+B\int_0^{x/t^{\frac{1}{1+\alpha}}}
\sigma_\alpha(w)\,dw, \quad  \, A,B\in\mathbb{R}.
\end{equation}

We now turn to the second self-similar reduction, given by \eqref{FODE-Piotr}. 
Using \eqref{ODE-P} and the relation between Riemann-Liouville and Caputo derivatives, we find that
\begin{equation}\label{phi}
\phi_\alpha(z)=
E_{\alpha,1+1/\alpha,1/\alpha}
\left(-\frac{z^{1+\alpha}}{1+\alpha}\right)
\end{equation}
is a solution to \eqref{FODE-Piotr} with $\phi(0)=1$. Thus, 
we obtain an 
explicit solution to \eqref{FDE}: 
\begin{equation}\label{Sol-FODE-Piotr}
u(x,t)=\frac{A}{t^{\frac{1}{1+\alpha}}} \phi_\al \left( \frac{x}{t^{\frac{1}{1+\alpha}}} \right),
\end{equation}
which corresponds to the superdiffusion kernel. The constant $A$ is chosen so that the mass is conserved.

It is worth emphasizing that the solutions obtained through the two self-similar reductions are fundamentally different. In particular, along $x=z_0t^{1/(1+\alpha)}$, with $z_0>0$ fixed, the solution \eqref{solu} is constant, whereas \eqref{Sol-FODE-Piotr} equals $A\phi_\alpha(z_0)t^{-1/(1+\alpha)}$. Thus the former remains bounded, while the latter diverges in absolute value as $t\downarrow0$ whenever $A\phi_\alpha(z_0)\neq0$.

\section{Existence and uniqueness results}\label{SectionExist}

So far in the literature we can find at least three approaches to proving existence of solutions to  \eqref{FDE} augmented with the initial condition and boundary data. We have:\\
(1) an approach based on special solutions to  \eqref{FDE} including the fundamental solution and resulting integral representation formulas \cite{NaRySa2022};\\
(2) viscosity solutions, \cite{NaRy};\\
(3) an approach based on the theory of dissipative operators and evolutionary processes, see \cite{Rys2020}.

\subsection{The fundamental solution and the representation formulas}\label{fundSol}

Special solutions expose properties of the problem we study. They are useful when the general solution is not available -- this was the initial motivation in the study of the Stefan problem. At times they lead to a construction of solutions. A well-known example is the fundamental solution, $\sG$,  to the heat equation.  The family $\sG(\cdot, t)$ can be seen as an approximation of the Dirac delta function $\delta_0$, $\sG$ has the form of $\frac 1{\sqrt{t}}\Psi(\frac x{\sqrt{t}})$, where the profile function $\Psi$ is $\frac1{\sqrt{2\pi}} e^{-\frac{y^2}{4}}$. The solution to the Cauchy problem for the heat equation can be recovered as the convolution of $\sG$ with the initial condition.  In case of the fractional diffusion \eqref{r-1} the situation is more complicated because we have  treat the initial boundary value problem \eqref{r-1} considered on the half-line.

We set
$$
\frac 1A = 2 \int_0^\infty \phi_\al(z)\, dz,
$$
where $\phi_\al$ is given by  \eqref{phi}. We define the profile function $\Phi$ by 
$$
\Phi(z) = A \phi_\al (z),\qquad z>0.
$$
We note the following properties of the profile function, see \cite[Theorem 1]{NaRySa2022}.
\begin{prop}
 The profile function  $\Phi$ satisfies:\\
 (a) $\Phi(x)>0$ for all $x>0$;\quad 
 (b)  $\Phi$ is decreasing;\quad
 (c) $\Phi$ is integrable and $\int_0^\infty \Phi(x)\,dx=\frac 12$.
\end{prop}

Positivity of  $\Phi$ can be established from \eqref{FODE-Piotr} or by using the maximum principle, details are to be found in \cite{NaRySa2022}.

We define the fundamental solution as follows

$$
\sE(x,t) = \frac 1{t^{1/(1+\alpha)}} \Phi\big(\frac x{ t^{1/(1+\alpha)}} \big).
$$
It is clear that $\sE(\cdot, t)$ is an approximation of $\frac12\delta_0.$

Our derivation of the representation formula for initial value problem is based on a formula for solutions to the heat equation on the first quadrant in the plane. It exploits in an essential way the plane and equation symmetry: an odd solution to the heat equation will satisfy the zero Dirichlet condition for $x=0$, while an even solution will have the zero slope at $x=0$. This kind of reasoning may be carried out in case of the fractional problem, however, we do not offer any derivation of this sort for the flux boundary data. In order to present the desired formulas based on the symmetries we mentioned we extend $\sE$ to $\bR^2$.
We set  $\sE$ equal to  zero on $\bR \times (-\infty, 0]$, finally we define
$$\sE(x,t) := \sE(|x|,t) \chi_{\bR_+}(t).$$
This extended $\sE$ has the desired properties, justifying the name of the fundamental solution.
\begin{theo}\cite[Theorem 2]{NaRySa2022}\label{prop1}
Let us suppose that  $g\in L^p(0,\infty),$ where  $p\in[1,\infty)$ and $g$ has compact support, (resp. $g\in C^0_c([0,\infty))$
and   we set
$$
\sE_t(x) = \sE(x,t).
$$
We define functions $w_1$, $w_2$ by the following formulas,
\begin{equation*}
w_1(x,t) = \int_0^\infty ( \sE_t(x-y) - \sE_t(x+y))g(y)\,dy,
\end{equation*}
\begin{equation*}
w_2(x,t)  = \int_0^\infty ( \sE_t(x-y) + \sE_t(x+y))g(y)\,dy.
\end{equation*}
Then, \\
(a) For all $t, R>0$ functions $w_1(\cdot,t)$ and $w_2(\cdot,t)$ belong to $C^{1+\alpha}([0,R])$, they are classical solutions to
\begin{equation*}
\begin{array}{ll}\displaystyle{
\frac{\partial w }{\partial t} - \frac{\partial  }{\partial x} D^\alpha  w = 0}      & x,t >0, \\
 ~ & ~\\
w(x,0) = g(x)     & x>0.
\end{array}
\end{equation*}
In addition $w_1$ (resp. $w_2$) satisfies the Dirichlet (resp. fixed slope) boundary condition,
\begin{equation*}
    w(0,t) = 0,\qquad (\hbox{resp. } w_x(0,t)=0)\qquad \hbox{for }t>0.
\end{equation*}
(b) The functions $w_1$ and $w_2$ belong to $L^\infty(\bR_+; L^p(\bR_+))$ if $p<\infty$ (resp. $w_1, w_2 \in L^\infty(\bR_+; C(\bR_+))$, when $g\in C^0_c([0,\infty))$).
The initial condition is satisfied in the sense below. However, when $g$ is continuous, we require $g(0) =0$ in case of the Dirichlet data,
\begin{equation*}
 \lim_{t\to 0}\|w_1(\cdot, t) - g\|_{L^p} =0, \qquad(\hbox{resp. }
\lim_{t\to 0}\|w_2(\cdot, t) - g\|_{L^\infty} =0).
\end{equation*}
\end{theo}

Even though the formulas for $w_1$ and $w_2$ are valid without the assumption of  the compact support of $g$, we cannot prove that these function satisfy the equation without it.

\subsection{The viscosity theory approach}\label{viscosity}

This approach is based on the maximum principle presented in Section \ref{extremos}. 

We would like to use it for the definition of viscosity solution of the following initial boundary value problem
\begin{align}\label{r-1}
&u_t(x,t) - \frac{\partial}{\partial x}D^{\al} u (x,t) =f, & (x,t) \in (0,b) \times(0,T)=:R_T, \nonumber\\
&u(x,t) = g(x,t), & (x,t) \in \partial_P R_T,
\end{align}
where $f\in C(\overline R_T)$ and $g\in C(\partial_P R_T)$ and $\partial_P R_T:= (\{ 0,b\} \times [0,T) )\cup ([0,b]\times \{ 0\})$ is the parabolic boundary of $R_T$. In order to facilitate further discussion we introduce the set \linebreak $R_{T,0}:= (0,b)\times [0,T)$ and
$$
\cC(R_{T,0})=\{\vfi \in C^{2,1}(R_T)\cap C(R_{T,0})\colon \forall t\in (0,T) \ \vfi_x(\cdot ,t)\in L^1(0,b)  \}.
$$
It is tempting to follow the standard approach and, for $u\in \cC(R_{T,0})$ a candidate for a subsolution, consider a test function $\vfi\in \cC(R_{T,0})$ such that $u-\vfi$  attains a maximum over $R_{T,0}$ at $(\hat x, \hat t)$. Then, $u_t = \vfi_t$ and $\frac{\partial}{\partial x}D^{\al} u \ge \frac{\partial}{\partial x}D^{\al} \vfi$ at $(\hat x, \hat t)$. Hence, our naive definition of the {\it viscosity subsolution to \eqref{r-1}} stipulate the following inequality at the maximum $(\hat x, \hat t)$:
$$
\vfi_t (\hat x, \hat t) \le \frac{\partial}{\partial x} D^{\al} \vfi (\hat x, \hat t) + f (\hat x, \hat t).
$$
The definition of a supersolution requires the opposite inequality where the difference  $u-\vfi$ attains a minimum. Of course, $u$ is a viscosity solution if it is a sub- and supersolution.

We can make this definition more formal, and we actually do so, see \cite[Definition 3.1]{NaRy}. However, it is more convenient to work with another
definition which does not calls for $C^{2,1}$ test functions. Let us stress that the equation has a fractional order smaller than 2.  In \cite{namba}
introduced the notion of viscosity solution to time fractional Hamilton-Jacobi equation which avoided  this high regularity of test functions. Later, Namba's approach was adapted in \cite{NaRy} to \eqref{FDE}. Here is the basic observation:

\begin{prop}(\cite[Proposition 2.1]{NaRy})
 If $u\in C^2(0,b)\cap C[0,b)$ and $u'\in L^1(0,b)$, then $\frac{d}{dx}D^{\al} u$ exists everywhere in $(0,b)$ and
 $$
 \frac{d}{dx}D^{\al} u (x) = J[u,u'](x) + K_{(0,x)}[u,u'](x),
 $$
\end{prop}
This proposition requires that we define new operators $J$ and $K$.
In principle that are  defined for a measurable function $u$ and a real number $p$,
\begin{align*}
&J[u,p](x)=\frac{\alpha(u(0)-u(x))+(\alpha+1)px}{x^{\alpha+1}\Gamma(1-\alpha)},\\
&K_{(a,b)}[u,p](x)=\frac{\alpha(\alpha+1)}{\Gamma(1-\alpha)}\int_a^b[u(x-z)-u(x)+pz]\frac{dz}{z^{\alpha+2}},
\end{align*}
where $0\le a<b<x$.

Here is our basic observation regarding operator $K$.

\begin{prop}\label{p:propertyofK}(\cite[Proposition 2.3]{NaRy})
Let $u$ be a real-valued upper semicontinuous function on $[0,b)$.  If $x\in(0,b)$, $\delta\in(0,x)$, and $p\in\mathbb{R}$, then $K_{(\delta,x)}[u,p](x)$ is well-defined and it is bounded from above.
If $u\in C^2(0,b)\cap C[0,b)$ and $p_x=u'(x)$, then $K_{(0,x)}[u,p_x](x)$ is well-defined for each $x\in(0,b)$.
\end{prop}

Now, we can define a general notion of viscosity solutions to \eqref{r-1}. For the sake of simplicity we present it here in a form, which is equivalent to the original definition presented in \cite{NaRy}. Since we are striving for a general notion we should introduce additional notation. Let $\Omega$ be a set in $\mathbb{R}^2$.
For a function $w:\Omega\to\mathbb{R}$ let $w^*$ and $w_*$ denote the upper semicontinuous envelope and the lower semicontinuous envelope, respectively.
Namely,
$$
w^*(z)=\lim_{\delta\to0^+}\sup\{w(\zeta)\mid \zeta\in \Omega\cap\overline{B_\delta(z)}\}
$$
and $w_*=-(-w)^*$.
Here and hereafter, $B_\delta(z)$ is an open ball in $\mathbb{R}^2$ centered at $z$ with radius $\delta$, i.e., $B_\delta(z)=\{\zeta\in\mathbb{R}^d\mid |z-\zeta|<\delta\}$, and $\overline{B_\delta(z)}$ is its closure.

Now, we are ready to introduce the main notion.

\begin{defi}\label{d-lep}(\cite[Definition 3.1, Proposition 3.3]{NaRy})
Let $u$ be a real-valued function on $R_{T,0}$ with $u^*<+\infty$ in $R_{T,0}$. Then, we shall say that  $u$ is a subsolution of \eqref{r-1} provided that for every $((\hat{x},\hat{t}),\varphi)\in R_T\times(C^{2,1}(R_T)\cap C(R_{T,0}))$ that satisfies $\max_{R_{T,0}}(u^*-\varphi)=(u^*-\varphi)(\hat{x},\hat{t})$,
$$
\varphi_t(\hat{x},\hat{t})\le J[\varphi,p](\hat{x},\hat{t})+K_{(0,\hat{x})}[\varphi,p](\hat{x},\hat{t})+f(\hat{x},\hat{t})
$$
holds with $p=\varphi_x(\hat{x},\hat{t})$.

We define a supersolution $v$ by requiring that $u_* >-\infty$ in $R_{T,0}$ and changing max to min and reversing the inequality signs. Finally, a real valued  function is a viscosity solution if it is a sub- and supersolution in the viscosity sense.
\end{defi}

The main feature of Definition \ref{d-lep} is that in a sense it separates the test function $\vfi$ from its derivative at $\hat x$. This proves convenient in the construction solutions based on Perron's method which yields the following result.

The quality of this definition is attested by the comparison principle.
Indeed, we can prove one:
\begin{theo}\label{t:comparison} (\cite[Theorem 4.1]{NaRy})
Let $u$ be a subsolution while $v$ be a supersolution of \eqref{r-1}.
If $-\infty<u^*\le v_*<+\infty$ on $\partial_p R_T$, then $u^*\le v_*$ in $R_T\cup\partial_p R_T$.
\end{theo}
The proof is based on the doubling variable technique. For a fixed $\eps>0$ an auxiliary function on $\overline R_T \times \overline R_T$ is defined by following formula
$$
\Phi(x,t,y,s):=u^*(x,t)-v_*(y,s)-\frac{|x-y|^2+|t-s|^2}{\varepsilon}.
$$
Since $u^*$ is upper semicontinuous and $v_*$ is lower semicontinuous we see that $\Phi$ attains a maximum at $(x_\varepsilon,t_\varepsilon,y_\varepsilon,s_\varepsilon)\in\overline{R_T}\times \overline{R_T}$. Its convergence is established by the standard tools, see \cite[Lemma 3.1]{user}, as well as $\lim_{\varepsilon\to0}\frac{|x_\varepsilon-y_\varepsilon|^2}{\varepsilon}=0.$ Our definition of the viscosity solution calls for a right parameter $p$, which need not be the derivative of $\vfi$. Here, the selection $p_\eps = 2(x_\eps - y_\eps)/ \eps$ will do the job. The main technical part of the proof is related to the limiting passages in operators $J$ and $K$. We refer the reader to \cite{NaRy} for the details.

An expected consequence of the comparison principle is uniqueness of solutions. Indeed, we have it.

\begin{coro}
There exists at most one viscosity solution for a given set of data $f$ and $g$.
\end{coro}
\begin{proof}
If $u$ and $v$ are two viscosity solutions corresponding to $f$ and $g$, then due to Theorem \ref{t:comparison} on $\partial_P R_T$ we have
$$
u_* \ge f \ge v^* \ge v_* \ge f \ge u^*.
$$
This implies $u = v$ as desired.
\end{proof}

The comparison principle is an important ingredient of the existence proof, which can be stated as follows. It turns out that we need a slightly improved regularity of $g$.
\begin{theo} (\cite[Theorem 5.6]{NaRy})\label{t:existence}
Assume that $f$ is bounded and continuous, and $g$ is uniformly continuous.
Then, there exists a bounded solution $u\in C(R_T\cup\partial_pR_T)$ of \eqref{r-1}.
\end{theo}
As we mentioned, the proof in \cite{NaRy} is based on Perron's method, which in turn requires  an ample supply of sub- and supersolutions,
because we need non-empty sets $S^+$ and $S^-$ of super- and subsolutions to \eqref{r-1}, respectively. Once we have them, we may define
$$
u(x,t)=\sup\{w(x,t) \mid w\in S_-\}\quad\text{and}\quad v(x,t)=\inf\{w(x,t)\mid w\in S_+\}
$$
for $(x,t)\in R_{T,0}$.

We can prove then that $u$ (resp. $v$) is not only a subsolution (resp. supersolution) but also it is a supersolution (resp. subsolution). This requires some work as attested in \cite{NaRy}. However, it is crucial to make sure the sets $S^+$ and $S^-$ are non-empty. Moreover, if we wish to solve the initial-boundary problem we need sub- / supersolutions satisfying the boundary and initial conditions.

Actually, we can do this due to a multi-stage process. Here, we indicate only how to construct a subsolution $\xi$, which is equal to $g$ in $\{0, b\}\times [0,T)$. In the first stage for $(y,s)\in \{0, b\}\times [0,T)$ we define $\xi_1^{y,s,\eps}: Q_T \cup \partial_P Q_T\to \bR$ by
$$
\xi_1^{y,s,\varepsilon}(x,t)=g(y,s)-2\varepsilon-(M_1+M_2+\|f\|_\infty)\rho^{{y}}(x)-M_2|t-s|
$$
and we also set
\begin{equation*}
	\rho^{{y}}(x)=\begin{cases}
		\displaystyle-\frac{1}{\Gamma(2+\alpha)}x^{1+\alpha}+\frac{C}{\Gamma(1+\alpha)}x^\alpha\quad&\text{when $y=0$,}\\
		\displaystyle-\frac{1}{\Gamma(2+\alpha)}(x^{1+\alpha}-l^{1+\alpha})\quad&\text{when $y=b$,}
	\end{cases}
\end{equation*}
where $C>b/(1+\alpha)$. We can choose such $M_1$ and $M_2$ that $\xi_1^{y,s,\varepsilon}$ is a subsolution. This is done in the course of proof of Proposition \cite[Proposition 5.4]{NaRy}. It can be also checked that $\xi_1^{y,s,\varepsilon} \le g$ on $\partial_P Q$. In the final step we set
$$
\xi (x,t) = \big(\sup\{ \xi_1^{y,s,\varepsilon}(x,t): (y,s) \in  \{0, b\}\times [0,T), \eps>0 \} \big)^*.
$$
We have to find separately subsolutions satisfying the initial condition.  Finally, we may conclude that $S^+$ and $S^-$ are non-empty. We refer the reader for details to  \cite[Section 5]{NaRy}.

In principle, the viscosity solution is obtained as a supremum of continuous subsolutions. Of course, if the family of functions we consider does not have  a common modulus of continuity there is no chance the supremum will be continuous. Here, the continuity of the viscosity solution is a result of the method based on the barrier functions, the details are in \cite[Proposition 7.2]{NaRy}. If we assume in addition that $g$ is bounded and Lipschitz continuous, then for each $t\in [0,T)$ the solution $u$ to \eqref{r-1} is such that $u(\cdot, t)$ is locally Lipschitz continuous, see  \cite[Proposition 7.3]{NaRy}).

Finally, it is interesting to note that solutions to \eqref{r-1} are continuous in a proper sense with respect to the differentiation  order $\alpha\in (0,1)$. Even we may have $\alpha =0$ or $\alpha =1$ in the limit. For details we refer to \cite[Theorem 6.1]{NaRy}

It is an open question if we can apply the theory of viscosity solutions to construct a solution to the Stefan problem. The paper by Kim and Po\v{z}\'ar, see \cite{inwon}, suggests that this is possible. This would offer a new perspective for the initial-boundary value problem \eqref{r-1}.

\subsection{The dissipative operators, analytic semigroups and evolutionary processes
}\label{SubSectAccretive}

The third and most fruitful approach in the study of the initial boundary value problem (IBVP for short) for \eqref{FDE} is based on functional analysis. This requires a careful choice of the ambient space $X$ (for the sake of simplicity we choose the complex space $L^2$) and the domain $D(A)\subset X$ for operator  $A: D(A)\to X$.
The domain encodes the boundary conditions. Our first goal could be to show that the couple $(A, D(A))$ defines an dissipative operator on $X$, i.e. $\operatorname{Re}(-A u,u )_{L^2}~\ge~0$, see \cite{pazy}, \cite{engel} for more on dissipative operators. The task of checking dissipativity is especially delicate for non-local operators, for which the boundary behavior of $u_x$ is tied to the very definition of the Caputo derivative. In fact, in  \cite{Rys2020} the operator $A=\frac{\partial}{\partial x}D^{\alpha}$ for $\alpha\in(0,1)$ was considered in $L^2(0,1)$ with domain
\begin{equation*}
 D(A)=\mathcal{D}^{\alpha}:=\{u\in H^{1+\alpha}(0,1):\ u_x\in {}_0H^{\alpha}(0,1),\ u(1)=0\},
\end{equation*}
where ${}_0H^{\alpha}(0,1)$ is the Sobolev space defined in \eqref{SobolevSpaces}.

For $\alpha>\frac12$, the condition $u_x\in{}_0H^\alpha$ 
guarantees that  the Neumann condition $u_x(0)=0$ holds as a trace. Moreover, for all $\al\in (0,1)$ we see  that $\frac{\partial}{\partial x}D^\alpha =\frac{\partial}{\partial x}I^{1-\alpha}u_x=\partial^\alpha u_x$ is well defined for  $u\in\mathcal{D}^{\alpha}$, because by Proposition \eqref{isom} the operator

$\partial^\al:{}_0H^\al(0,1)\to L^2(0,1)$ is an isomorphism. 

The key point is that $-A$ is dissipative on $\mathcal{D}^\alpha$. More precisely, Proposition \ref{p-pos} implies
\begin{equation*}
  \operatorname{Re}\Big(-A u,u\Big)_{L^2}\ \ge\ c_\alpha\|u\|^2_{H^{\frac{1+\alpha}{2}}(0,1)},
 \qquad
 \Big|\Big(A u,u\Big)_{L^2}\Big|\ \le\ b_\alpha\|u\|^2_{H^{\frac{1+\alpha}{2}}(0,1)},
\end{equation*}
for $u\in\mathcal{D}^\alpha$. The first estimate combined with existence of $\la> 0$ such that
$R(\lambda I-A)=L^2(0,1)$, yields a $C_0$-semigroup of contractions by the Lumer--Phillips theorem, see \cite{engel}, \cite{pazy}.

The second bound forces the numerical range to stay inside a sector, and this implies  analyticity of the semigroup, see \cite{pazy}. Since $A$ is not self-adjoint, no eigenfunction expansion is available, i.e. the Galerkin methods does not work, so these estimates are the main tool. As a consequence, we have the following result.
\begin{theo}{  
(\cite[Theorem 3]{Rys2020})}.
For every $u_0\in L^2(0,1)$ the problem 
\begin{equation}\label{IBVP}
\begin{array}{lll}
(i) & u_t(x,t)-\frac{\partial}{\partial x}D^\alpha u(x,t)=0 & 0<x<1,\, 0<t<T,\\
(ii) & u_x(0,t)=0, \, u(1,t)=0 & 0<t<T,\\ 
(iii) & u(x,0)=u_0(x) & 0< x<1,
\end{array}\end{equation}
admits a unique solution in $C([0,T];L^2)\cap C((0,T];\mathcal{D}^\alpha)\cap C^1((0,T];L^2)$ with $$\|u(t)\|_{L^2}+t\|u_t(t)\|_{L^2}\le c\|u_0\|_{L^2}.$$
\end{theo}

We now extend the classical IBVP to a moving-boundary setting.
Specifically, we consider the case in which the right boundary is described by a time-dependent function $x=s(t)$. The analyzed case with classical Neumann condition was studied in \cite{Ry1-2020}. More precisely, we consider the problem 
\begin{equation}\label{MBPN}
\begin{array}{lll}
(i)&
u_t(x,t)-\frac{\partial}{\partial x}D^\al u(x,t) = 0,
&0<x<s(t),\quad 0<t<T,\\[2mm]
(ii)&
u_x(0,t)=0, u(s(t),t)=0,
&0<t<T,\\[2mm]
(iii)&
u(x,0)=u_0(x)\geq0,
&0<x<s(0)=s_0,\\[2mm]
\end{array}
\end{equation}

Existence and uniqueness of solution to this problem can be proved by transforming  the moving boundary in a fixed one by introducing the following transformation:
\[
p=\frac{x}{s(t)}, \qquad
v(p,t)=u(s(t)p,t),
\]
which leads to 

 \begin{equation}\label{MBP-transf}
     \begin{array}{lll}
(i)&v_t(x,t)
-x\frac{\dot{s}(t)}{s(t)}v_x(x,t)
-\frac{1}{s^{1+\al}(t)}
\frac{\partial}{\partial x}D^\al v(x,t)
=0 & 0<x<1, \, 0<t<T\\
(ii)&v_x(0,t)=0, \, v(1,t)=0 & 0<t<T\\ 
(iii)&v(x,0)=v_0(x)\geq 0, & 0<x<1.
\end{array}
\end{equation}

Since the prescribed boundary is nondecreasing and $s(0)=s_0>0$, we have $s(t)\geq s_0$. Thus the transformation is well defined throughout $[0,T]$. 

The resulting nonautonomous evolution problem can be studied using evolution-operator theory. This yields existence, uniqueness, and regularity of the temperature for the prescribed boundary as it is stated in the following theorem.

\begin{theo}\cite[Theorem 3]{Ry1-2020}\label{ExFSSP-al-NC}
Let $b,T>0$, $\alpha\in(0,1)$ and $s$ satisfying \eqref{zals} 

Let us assume that $u_0\in H^{1+\alpha}(0,s_0)$, $u_0'\in {}_0H^\alpha(0,s_0)$ and $u_0(s_0)=0$. 
Then, there exists a unique solution $u$ to \eqref{MBPN} such that 
$u\in C(\overline{Q_{s,T}})$,
$u_t,\frac{\partial}{\partial x}D^\alpha u\in C(Q_{s,T})$.
Moreover, in the case $\alpha\in(\frac{1}{2},1)$, $u_x\in C(\overline{Q_{s,T}})$, while in the case $\alpha\in(0,\frac{1}{2}]$,
$u_x\in C\left(\overline{Q_{s,T}}\setminus\bigl(\{t=0\}\times[0,s_0]\bigr)\right).$
Finally, there exists $\beta\in(\alpha,1)$, such that for every $t\in(0,T]$ and every $0<\varepsilon<\omega<s(t)$ we have
$u(\cdot,t)\in    W^{2,\frac{1}{1-\beta}}(\varepsilon,\omega).$
\end{theo}
\begin{remark}
Note that the last regularity statement in Theorem \ref{ExFSSP-al-NC} is required for the maximum and comparison principles, which in turn yield uniqueness results.  Also, it can be enunciated in terms of the fractional Sobolev spaces as follows: There exists $\beta>\frac{1}{2}$ such that for every   
$t\in (0,T]$ and every $0<\varepsilon<\omega<s(t)$ there holds $u_x(\cdot, t)\in H^{\al+\be}(\varepsilon,\omega)$. 
\end{remark}

As discussed above, the choice of boundary conditions plays a crucial role in the semigroup approach, since the properties of the fractional diffusion operator depend on its domain. In particular, replacing the homogeneous Neumann condition at $x=0$ with a Dirichlet condition requires a different realization of the diffusion operator. This difficulty was addressed in \cite{RoRyVe2026}, where the moving-boundary problem with homogeneous Dirichlet conditions at both endpoints was studied. Although the same change of variables can be used to transform the moving domain into a fixed reference interval, a suitable operator domain must be introduced to establish the properties required by the theory of evolution operators. More precisely, we define
\[
D(A)=\widetilde{\mathcal V}_\alpha
=\left\{
u=w-w(1)x^\alpha:
w\in {}_0H^{1+\alpha}(0,1)
\right\}.
\]

With this choice of domain, the associated evolution problem is studied by first constructing a mild solution through an integral equation formulation. Its regularity properties are then used to establish that it satisfies the original moving-boundary problem with Dirichlet type condition given by
\begin{equation}\label{MBP}
     \begin{array}{lll} (i)& u_t(x,t)=\frac{\partial}{\partial x}D^\alpha u(x,t) & 0<x<s(t),\, 0<t<T,\\
(ii)& u(0,t)=0, \, u(s(t),t)=0 & 0<t<T\\ 
(iii)& u(x,0)=u_0(x)\geq 0, & 0<x<s(0)=s_0.
\end{array}
\end{equation}
Under suitable assumptions on the prescribed moving boundary $s$ and the initial data $u_0$, existence and uniqueness of a solution to the corresponding evolution problem were established in \cite{RoRyVe2026} for $\alpha\in\left(\frac{1}{2},1\right)$ and $s(0)=s_0>0$. The solution also enjoys additional regularity properties, which play an important role in the subsequent analysis of the free-boundary problem.

Problem \eqref{MBP}, with the Dirichlet condition at $x=0$ replaced by a prescribed fractional flux, was studied in \cite{RoRyVe2022}, where the solution is decomposed into a term satisfying the flux condition and a remainder that can be treated by evolution-operator methods.

\section{The Stefan problem}\label{SectionSte}
In this section, we present several results concerning classical free boundary problems, known as Stefan problems, which were introduced in Section \ref{intro}. These results build upon many of the findings presented in Section 3 on moving boundary problems and rely on the use and analysis of the self-similar solutions derived in Section \ref{SubsectSimilar}.

\subsection{Existence results}\label{SubSteExist}

Building on the analysis presented in section \ref{SubSectAccretive}, the authors considered the following space-fractional Stefan problem
\begin{equation}\label{FSP-b}
 \begin{array}{lll}
(i) & \frac{\partial}{\partial t}u(x,t)-\frac{\partial}{\partial x}D^\alpha u (x,t)=0, & 0<x<s(t),0<t<T,\\
(ii) & u(s(t),t)=0 & 0<t<T,\\
(iii) & u(x,0)=u_0(x), & 0<x<s(0)=s_0,\\
(iv) & \dot{s}(t)=-(D^\alpha u)(s(t),t), &   0<t<T, 
\end{array}
\end{equation}
with homogeneous Dirichlet boundary condition, 
\begin{equation}\label{StePrD}
u(0,t)=0, \quad\quad 0<t<T,\\
\end{equation}
and proved the following result.
\begin{theo}\cite[Theorem 4.10]{RoRyVe2026}\label{existsanduniqueSP}
Let $b,T>0$, $\al\in \left(\frac{1}{2},1\right)$. Furthermore, let $u_0$ be a nonnegative function defined on $[0,s_0]$ such that $v_0(x):=u_0(s_0x)$ verifies $v_0\in \widetilde{\mathcal{V}}_\al$. Moreover, suppose that there exists a positive constant $M$ such that,
\begin{equation}\label{acotu0}
u_0(x)\leq \frac{M}{2\Gamma(1+\al)} (s_0^\al-x^\al), \quad x\in[0,s_0].
\end{equation}
Then, there exists a unique solution $(u,s)$ to Problem \eqref{FSP-b} with \eqref{StePrD},
such that \eqref{zals}, $u \in C(\overline{Q_{s,T}})$, $u_t, \frac{\partial}{\partial x}D^\al u\in C(Q_{s,T})$, and for all $t\in (0,T]$, $u(\cdot,t)\in AC[0,s(t)]$, $u_t(\cdot,t), \frac{\partial}{\partial x}D^\al u(\cdot,t)\in L^2(0,s(t))$. Furthermore, for every $\beta\in\left(\frac{1}{2},\al\right)$ we have $u_x(\cdot,t)\in H^{\al+\beta}(\varepsilon,\omega)$ for all $t\in (0,T]$ and $0<\varepsilon<\omega<s(t)$.
\end{theo}

A key ingredient in the proof is an integral formulation of the Stefan condition, given by
\begin{equation}\label{CondInt2general}
s^2(t)=s_0^2+2\int_0^{s_0} x u_0(x)\dd x-2\int_0^t I^{1-\al} u(s(\tau),\tau)\dd \tau-2\int_0^{s(t)}x u(x,t)\dd x.
\end{equation}
which, combined with the regularity properties of the associated evolution problem and a fixed-point argument, gives the existence and uniqueness result for the free boundary problem.\\

We next consider the following prescribed fractional flux at the fixed boundary
\begin{equation}\label{StePrN}
-D^\al u(0^+,t)=h(t)\geq0, \quad\quad 0<t<T.
\end{equation}

Problem \eqref{FSP-b} with \eqref{StePrN} was studied in \cite{RoRyVe2022}.
As in the Dirichlet case, an integral formulation of the Stefan condition plays an important role in the analysis of the free-boundary problem. In particular, it was shown in \cite[Theorem 2.13]{RoRyVe2022} that, under suitable regularity assumptions, the fractional Stefan condition \eqref{FSP-b}$-(iv)$ is equivalent to
\begin{equation}\label{CondInt2generalNF}
s(t)=s_0+\int_0^t h(\tau)\,\dd\tau+\int_0^{s_0} u_0(x)\,\dd x-\int_0^{s(t)}u(x,t)\,\dd x.
\end{equation}

For $s_0>0$, the construction of the solution to Problem \eqref{FSP-b} with \eqref{StePrN} combines \eqref{CondInt2generalNF} with a reference-domain evolution problem. Nonzero fractional flux requires a decomposition $u=u_{\mathrm{reg}}+u_{\mathrm{sin}}$, where the singular part carries the prescribed boundary flux, while the regular remainder is treated using evolution operators. This is necessary because $D^\alpha u(0^+)=0$ for $u\in H^{1+\alpha}$. Flux estimates and a fixed-point argument yield existence, while comparison gives uniqueness
\cite{RoRyVe2022}.

\begin{theo}\cite[Theorem 3.14]{RoRyVe2022}\label{finala}
Let $s_0, T > 0$ and $\al \in (0,1)$. Let us assume that, $h$ is a non-negative function in  $W^{1,\infty}(0,T)$,  $\uz$ satisfies $u_{0}(s_0) = 0$, $u_{0} \in H^{\theta(1+\al)}(0,s_0)$ for fixed $\theta \in (\frac{1}{2(\al+1)},1)$ and $0\leq \uz(x)\leq \frac{M}{\G(1+\al)}(s_0^\al-x^\al)$, where $M=||h||_{\infty}$.
Then, there exists a unique solution $(u,s)$  to Problem \eqref{FSP-b} with \eqref{StePrN} in the sense of \cite[Definition 2.11]{RoRyVe2022}, satisfying: there exists $\beta > \frac{1}{2}$, such that for every $t \in (0,T]$ and every $0<\ve<\omega<s(t)$ there holds $u_{x}(\cdot,t)\in H^{\al+\beta}(\ve,\omega)$. Finally, if $\uz \not\equiv 0$ or $h \not\equiv 0$ then $0 < \dot{s}$ a.e. on $[0,T]$.
\end{theo}

When $s_0=0$, the transformation to a fixed reference interval degenerates at $t=0$.
Uniform estimates for approximating problems with $s_{0,m}\downarrow0$ yield the following existence result for a limit solution.

\begin{theo}\cite[Theorem 4.5]{RoRyVe2022}
Let us assume that $h$ is a nonnegative function in $W^{1,\infty}(0,T)$. Then, the space-fractional Stefan Problem \eqref{FSP-b} with \eqref{StePrN} with $s_0=0$ admits a limit solution $(u,s)$ in the sense of \cite[Definition 2.12]{RoRyVe2022}, such that $s(0)=0$, $u\in C(\overline{Q_{s,T}})$, $u\geq 0$ in $Q_{s,T}$, $s\in C^{0,1}[0,T]$, $0\leq \dot{s}\leq \|h\|_{L^\infty(0,T)}$, and
\begin{equation}
\|u(\cdot,t)\|_{L^2(0,s(t))}\in L^\infty(0,T), \|u(\cdot,t)\|_{H^{\frac{1+\alpha}{2}}(0,s(t))}\in L^2(0,T),
\end{equation}
\begin{equation}
\|u_t(\cdot,t)\|_{H^{\frac{1-\alpha}{2}}(0,s(t))}, \left\|\frac{\partial}{\partial x}D^\alpha u(\cdot,t)\right\|_{H^{\frac{1-\alpha}{2}}(0,s(t))}\in L_{\mathrm{loc}}^2(0,T].
\end{equation}
\end{theo}

Unlike the case $s_0>0$, the existence result for $s_0=0$ is obtained in a weaker solution framework. In particular, uniqueness of the limit solution remains an open problem within the analysis developed in \cite{RoRyVe2022}.

\subsection{Explicit solutions for the fractional Stefan problem}\label{SubSteExpl}

In this section, we consider the following problem  
\begin{equation}\label{FSP-NoBC}
\begin{array}{lll}
(i) & u_t-\partial_xD^\alpha u=0,
&0<x<s(t),\quad 0<t<T,\\
(ii) & u(s(t),t)=0,
&0<t<T,\\
(iii) & s(0)=0, &\\
(iv) & \dot{s}(t)=-D^\alpha u(s(t)^-,t),
&0<t<T.
\end{array}
\end{equation}
with either the
Dirichlet condition
\begin{equation}\label{DBC}
u(0,t)=U_0,\qquad 0<t<T,
\end{equation}
or the fractional Neumann condition
\begin{equation}\label{NBC}
-D^\alpha u(0^+,t)
=g_0t^{-\alpha/(1+\alpha)},\qquad g_0>0,\quad 0<t<T.
\end{equation}

Using the self-similar family \eqref{solu}, we obtain the following explicit solutions.

\begin{theo}\cite[Theorems 2 and 3]{RoTaVe2022}\label{SelfSimSols} An explicit solution for the fractional space one-phase Stefan-like problem \eqref{FSP-NoBC} with \eqref{DBC} is given by 
\begin{equation}\label{solueq53}
u_\al(x,t)=U_0-\frac{U_0}{\displaystyle\int_0^{\xi_\al} \sigma_\al(w)\dd w} \int_0^{x/t^{1/(1+\al)}} \hspace{-0.5cm}\sigma_\al(w)\dd w,\quad\quad
s_\al(t)=\xi_\al t^{\frac{1}{1+\alpha}}, \quad t\, \in \, (0,T),
\end{equation}
and for problem \eqref{FSP-NoBC} with \eqref{NBC} is given by
\begin{equation}\label{solFSP-N-new}
u_\al(x,t)=\frac{g_0}{\Gamma(\alpha)} \int_{x/t^{1/(1+\al)}}^{\eta_\al}\sigma_\alpha(w)\dd w,\quad\quad 
s_\al(t)=\eta_\al t^{\frac{1}{1+\alpha}},\quad t\, \in \, (0,T).
\end{equation}
Here $\sigma_\al$ was defined in \eqref{sigma}, and the parameters  $\xi_\alpha$ and $\eta_\alpha$ are the unique positive solutions of
\[
\xi_\alpha=H_D(\xi_\alpha),
\qquad
\eta_\alpha=H_N(\eta_\alpha),
\]
respectively, where
\begin{equation}\label{fcHeq53}
H_D(x) = \frac{U_0\left(\Gamma(\alpha)(1+\alpha)-\displaystyle\int_0^x w\sigma_\al(w)\dd w\right)}{\displaystyle\int_0^x\sigma_\al(w)\dd w}, \quad x > 0,
\end{equation}
and
\begin{equation}\label{fcH2}
H_N(x)=g_0\left((1+\alpha)-\frac{1}{\Gamma(\alpha)}\int_0^x w\sigma_\al(w)\dd w\right), \quad x > 0.
\end{equation}
\end{theo}

We now present a novel result for fractional Stefan problems, which establishes consistency with the results previously obtained in the classical setting \cite{Ta1981}. More precisely, it proves the equivalence between a Dirichlet-type formulation and a flux-type formulation of the problem. The availability of these two equivalent formulations is particularly valuable, as it may facilitate the derivation of existence and uniqueness results, as well as the study of qualitative properties of solutions, while providing greater flexibility in the treatment of different boundary conditions and in the construction of explicit solutions.

\begin{prop}
Consider Problem \eqref{FSP-NoBC} with \eqref{DBC} for the boundary condition
\begin{equation}\label{condDinN}
U_0=\frac{g_0}{\Gamma(\al)}\int_0^{\eta_\al}\sigma_\al(w)dw,
\end{equation}

where $\eta_\al$ is defined in Theorem \ref{SelfSimSols}. Then Problems \eqref{FSP-NoBC} with \eqref{DBC} and \eqref{FSP-NoBC} with \eqref{NBC} are equivalent.

\end{prop}

\begin{proof}
Consider first Problem \eqref{FSP-NoBC}-\eqref{DBC} with $U_0$ given by \eqref{condDinN} and $s_D(t)=\xi_\al t^\frac{1}{1+\al}$ and $s_N(t)=\eta_\al t^\frac{1}{1+\al}$. Then, $\xi_\al$ is the unique solution to $H_D(x)=x$ and $\eta_\al$ is the unique solution to $H_N(x)=x$ where $H_D$ and $H_N$ are defined respectively in \eqref{fcHeq53} and \eqref{fcH2}. Computing $H_D(\eta_\al)$, we obtain that
\begin{equation}
\begin{split}
H_D(\eta_\al)
&=\frac{\frac{g_0}{\Gamma(\al)}\int_0^{\eta_\al}\sigma_\al(w)dw\left(\Gamma(\alpha)(1+\alpha)-\displaystyle\int_0^{\eta_\al} w\sigma_\al(w)\dd w\right)}{\displaystyle\int_0^{\eta_\al}\sigma_\al(w)\dd w}=H_N(\eta_\al)=\eta_\al.
\end{split}
\end{equation}
Hence, $\eta_\al$ satisfies $H_D(x)=x$. By uniqueness of positive solution, we conclude that $\eta_\al=\xi_\al$. Then, computing $u_D$ with $U_0$ given by \eqref{condDinN} it is easy to see that $u_D(x,t)=u_N(x,t)$.

\end{proof}


\section{Conclusions and outlook}
We have seen that we could treat the initial-boundary value problem for the diffusion equation \eqref{FDE} in fixed domains and the corresponding Stefan problem for various conditions on the fixed part of the boundary. However, we did not extensively treat the case of the fixed flux boundary datum. Here, the flux is $- D^\al u.$ We have also noticed that regularity of solution is limited because solution to the IBVP may be decomposed into the regular and singular part which looks like $x^\al \varphi(x)$ in a neighborhood of $x=0$. This lead to technical difficulties.
 
We showed existence of a couple of self-similar solutions, which play a role in exposing the behavior of solutions as well as they lead to a construction of fundamental solutions and integral representation formulas. 

We have not dealt with the asymptotic behavior of solution, since their number is limited. One of them is the estimates on the decay of solutions on
the half-line, see \cite{basia}. The long time behavior for the Stefan problem is a subject of on-going work.

Finally, we would like to indicate a few open problems. One of them is the question of whether viscosity methods can be used to construct solutions to the Stefan problem. Another is the dependence of solutions to the problems we discussed here on the differentiation order $\alpha$. The continuous dependence has been established only for viscosity solutions on a fixed domain.

\end{document}